\documentclass[11pt]{amsart}
\usepackage{amsmath,amssymb}
\usepackage[hidelinks]{hyperref}
\hypersetup{pdftitle={At most twenty-two alpha-points in a binary q-Fano plane},pdfauthor={Michael Braun}}
\newtheorem{theorem}{Theorem}
\newtheorem{lemma}[theorem]{Lemma}
\newtheorem{proposition}[theorem]{Proposition}
\newcommand{\F}{\mathbb F}

\usepackage{booktabs}
\title[Alpha-points of the binary \(q\)-Fano plane]
{At most twenty-two alpha-points in a binary \(q\)-Fano plane}
\author{Michael Braun}
\address{Department of Computer Science, Hochschule Darmstadt, Darmstadt, Germany}
\email{michael.braun@h-da.de}
\subjclass[2020]{05B07, 51E20, 94B05}
\keywords{\(q\)-Fano plane, \(q\)-Steiner system, alpha-point, beta-flat, projective code}
\begin{document}

\begin{abstract}
A point of a binary \(q\)-analog of the Fano plane is an
alpha-point if the derived line spread at that point is
Desarguesian. We prove that a putative binary \(q\)-Fano plane has
at most \(22\) alpha-points. The proof compares the polarities
obtained in different hyperplane sections. If three alpha-points
lie on a line, their derived spreads define a linear operator on
the five-dimensional space of hyperplane normals through the
line. A hyperplane that carries a polarity must have its normal
in an eigenspace of this operator. Counting the alpha-points in
the resulting pencils restricts the geometry of large alpha
sets. The remaining cases reduce to binary projective codes and
finite tests on their residual point sets. We describe these
tests as exact enumerations, including the branching rules and
the counts at each stage. The computation does not assume any
automorphisms of the design and does not use a solver or a
classification database. The result is a necessary condition
and does not decide existence.
\end{abstract}
\maketitle

\section{Introduction}

A binary \(q\)-analog of the Fano plane is a family \(\mathcal D\)
of \(3\)-dimensional subspaces of \(V=\F_2^7\) in which every
\(2\)-dimensional subspace belongs to exactly one member. Its
members are called \emph{blocks}. At a point \(P\), the blocks
through \(P\) induce a line spread in \(V/P\). If the spread
comes from the one-dimensional subspaces of an \(\F_4\)-vector
space structure on \(V/P\), we call \(P\) an \(\alpha\)-point.
We write \(A\) for the set of these points.

\begin{theorem}\label{thm:22}
If a binary \(q\)-analog of the Fano plane exists, it has at most
\(22\) \(\alpha\)-points.
\end{theorem}

Kiermaier \cite{Kiermaier} showed that the non-\(\alpha\)-points
meet every hyperplane. Kurz \cite{Kurz} strengthened this
substantially: every hyperplane contains at most \(22\)
\(\alpha\)-points, and there are at most \(42\) in the whole
space. An online report by Codex and Filipp Zakharov gives a global
bound of \(39\) by excluding another case in an abstract
hyperplane section.\footnote{\href{https://isitsolved.com/journal/2611.00173/the-41-bound-for-alpha-points-is-not-sharp-every-binary}{Public report iis:2611.00173}.}
We mention this subsequent bound for context; our argument
uses neither the report nor its formalization.

The key observation is that the local polarities in different
hyperplanes cannot vary independently. Imagine a line whose
three points are all \(\alpha\)-points. In any polarized
hyperplane on that line, the three rows of the alternating
form indexed by those points must add to zero. Yet each row
is already prescribed by its derived spread. Thus the normals
of all these hyperplanes must pass the same linear test.
Comparing that test with point counts in pencils is particularly
effective when there are \(23\) or more \(\alpha\)-points.

We first set up the hyperplane counts and explain the operator
test. We then exclude the large configurations by size, using
two finite routines: enumeration of short residual caps and
a test for whether the required lines of a polarized section
can be covered. Their inputs, completeness arguments and outputs
are given in Appendix~\ref{app:computation}, so that neither a
stored list of caps nor a solver certificate is needed to reproduce
the proof.

\section{Hyperplane sections and pencil counts}\label{sec:setup}

All dimensions are vector dimensions; over \(\F_2\), we freely
identify a point with its unique nonzero vector. In a hyperplane
\(H\) the induced section has \(45\) blocks, with five through
each point and no repeated line. A \(5\)-space contains exactly
five blocks. It is called a \(\beta\)-flat when those blocks
all pass through a common point, its \emph{focus}. Write \(F_H\)
for the set of foci of \(\beta\)-flats lying in \(H\).
For an \(\alpha\)-point \(P\in H\), the largest
\(\F_4\)-subspace of \(H/P\) is a \(4\)-dimensional binary space.
Its inverse image in \(H\) is the \(\beta\)-flat with focus
\(P\). In particular \(A\cap H\subseteq F_H\).
These section parameters and focal properties are from
\cite[Lemma~2.2 and Section~3]{Kurz}.

When \(F_H\) spans \(H\), Kurz's alternating form \(b_H\)
has \(P^\perp\) equal to the \(\beta\)-flat focused at \(P\)
for every \(P\in F_H\) \cite[Lemma~5.3]{Kurz}. We say that
such a section is \emph{polarized} when \(b_H\) is
nondegenerate. A subspace on which \(b_H\) vanishes is called
totally isotropic, abbreviated TI. A focus is called \emph{pure}
if all five section blocks through it are TI. We will use three
facts from \cite[Lemmas~5.4--5.6]{Kurz}: a non-TI block contains
at most one focus; an impure focus lies on two or four non-TI
blocks; and the pure foci are pairwise orthogonal.

\begin{lemma}\label{lem:local-summary}
If \(F_H\) spans \(H\), then \(|F_H|\le17\). If it also has
at least \(12\) points, the section is polarized.
\end{lemma}
\begin{proof}
The first statement is proved in Appendix~\ref{app:foci}
by analyzing the two largest spanning cases permitted by Kurz.
For the second, Kurz's lemma gives either a nondegenerate form
or a radical \(R\) of dimension two. Suppose the latter.
In the symplectic quotient \(H/R\), distinct foci have distinct
nonzero images: equal images would give the same perp and
hence the same \(\beta\)-flat. At most three quotient points
are missing from the images.

No block can contain \(R\). Its image would be a point \(x\),
and among the seven nonzero points of \(x^\perp\) at least
four are focal images. Their representatives must be in the
block, since it lies in each of their \(\beta\)-flats, but the
block has only one nonzero quotient image. Thus each block
meeting \(R\) in a point projects to a line. No two project to
the same line: they would lie in its \(4\)-dimensional inverse
image and share a line. If a projected line \(Y\) is non-TI,
all three points of \(Y^\perp\) must be missing from the focal
images, as \(Y\) and \(Y^\perp\) are disjoint. Hence there is
at most one such projected line.

Choose two distinct points of \(R\) whose five incident blocks
all project to TI lines. In each of these two lists of lines,
every focal image occurs once. Indeed its representative is
joined to the chosen point of \(R\) in a unique block of its
\(\beta\)-flat; and every projected TI line containing the
image comes from a block in that same \(\beta\)-flat. The
remaining point slots, at most three, must contain each missing
point once. Their sum is the sum of the missing points because
each binary line has vector sum zero; with at most three
distinct missing points, a repeated entry would change that
sum. Thus the two lists are disjoint symplectic spreads of
\(W(2)\), contrary to \cite[Lemma~4.5]{Kurz}.
\end{proof}

For the rest of the proof assume \(n=|A|\ge23\). Kurz's
per-hyperplane bound implies that \(A\) spans \(V\). Choose a
hyperplane maximizing its intersection with \(A\). That
intersection spans the hyperplane: otherwise we could adjoin
a point of \(A\) outside it to the span and fit the enlarged
set into another hyperplane. The maximizing section therefore
has at most \(17\) alpha-points by Lemma~\ref{lem:local-summary},
so the bound applies to every hyperplane.

For a \(j\)-space \(W\) put \(a(W)=|A\cap W|\). Counting how
often each point is in a hyperplane on \(W\) gives
\begin{equation}\label{eq:pencil}
 \sum_{H\supseteq W} a(H)
   =(2^{6-j}-1)n+2^{6-j}a(W).
\end{equation}
For instance, for a \(5\)-space the three hyperplanes on it
count its points three times and all other points once.
If \(a(H)=k\ge12\) and \(A\cap H\) did not span \(H\), a
\(5\)-space in \(H\) containing it would give
\(n+2k\le k+34\), which is impossible for \(n\ge23\).
Therefore any hyperplane with at least \(12\) alpha-points
is polarized. We repeatedly use the following consequence:
a set of \(h\) hyperplanes with at most \(s\) eligible
polarized normals has total intersection size at most
\(17s+11(h-s)\).

\section{Comparing the polarities}\label{sec:operators}

For an \(\alpha\)-point \(P\), choose a multiplication
operator \(J_P\) for a generator of \(\F_4^\times\) on
\(V/P\). We write \(J_P^*f=fJ_P\) on the annihilator
\(P^\circ\subseteq V^*\). If \(H=\ker f\) contains \(P\),
its \(\beta\)-flat through \(P\) is cut out in \(H\) by
\(J_P^*f\). The restriction is nonzero: otherwise \(H/P\)
would be an \(\F_4\)-space of odd binary dimension. Over
\(\F_2\) a hyperplane kernel determines its defining nonzero
form uniquely. Thus, whenever \(H\) is polarized,
\begin{equation}\label{eq:rows}
            b_H(P,\cdot)=(J_P^*f)|_H .
\end{equation}
If points sum to zero, so do their rows in \eqref{eq:rows}.
In particular the sum of the corresponding \(J_P^*f\) lies
in \(\langle f\rangle\). Choosing the other generator of
\(\F_4^\times\) replaces \(J_P\) by \(J_P+I\), which only
shifts the resulting sum by a scalar operator and does not
change which normals pass the test.

\begin{lemma}\label{lem:spread}
Let \(X=\F_2^4\), and let \(k=3\) or \(4\). Take \(k\)
pairwise disjoint line spreads of \(X\), i.e., no two of the
spreads share a line. Each \(3\)-space \(K\) of \(X\) contains
one line of each spread. Label that line by the unique nonzero
linear form on \(K\) having it as kernel. There are at most
seven \(3\)-spaces in which the \(k\) labels sum to zero.
\end{lemma}
\begin{proof}
Each \(3\)-space contains exactly one line of a spread, by counting
the seven points inside and the eight outside it. In this application,
the spreads are Desarguesian; indeed every line spread of
\(\F_2^4\) is Desarguesian. To see the latter, take two spread
lines as complementary \(2\)-spaces. The other three lines are
graphs of invertible \(2\times2\) binary matrices with pairwise
invertible differences. After making one graph the identity,
the other two matrices have no nonzero fixed vector, so they
are the two order-three matrices in \(\mathrm{GL}(2,2)\).
This is the field model. Choose multiplication operators \(J_i\)
for these \(\F_4\)-structures, with \(J_i^2+J_i+I=0\).
For \(K=\ker f\), where \(f\ne0\) belongs to \(X^*\), its unique
\(\F_4\)-line for \(J_i\) is \(\ker f\cap\ker(fJ_i)\).
Thus the zero-sum test is equivalent to \(fM\in\{0,f\}\),
where \(M=J_1+\cdots+J_k\).

For \(k=3\), if \(M\) were scalar then \(J_3=J_1+J_2+\epsilon I\).
The three quadratic equations imply \(J_1J_2+J_2J_1=I\).
But then \(J_1^2J_2+J_2J_1^2=J_1 I+I J_1=0\), whereas
\(J_1^2=J_1+I\) gives \(J_1^2J_2+J_2J_1^2=I\).

For \(k=4\), if \(M\) were scalar then the four line labels
would sum to zero in every plane \(K\). They are distinct,
so no three of its selected lines are concurrent. Fix a point
\(x\) of \(X\). The directions of the four spread lines through
\(x\) give four points of the Fano plane \(X/\langle x\rangle\);
no three are collinear, since that would produce three concurrent
selected lines in a plane. The other three directions form a line
of this Fano plane, and their lifts are the three remaining
lines on \(x\) in a plane \(\Pi(x)\). For distinct points \(x,y\),
membership \(y\in\Pi(x)\) is equivalent to \(\langle x,y\rangle\)
belonging to none of the four spreads, hence to \(x\in\Pi(y)\).
For nonzero \(x\) take the unique nonzero linear form
\(b(x,\cdot)\) with kernel \(\Pi(x)\), and let \(b(0,\cdot)=0\).
This is symmetric since we work over \(\F_2\), hence bilinear;
it is alternating and nondegenerate. Its TI lines are exactly
those not belonging to the four spreads. But a spread in a
symplectic \(4\)-space has an even number of non-TI lines:
there are \(15\cdot8/2=60\) nonorthogonal pairs, pairs between
any two different spread lines contribute an even number, and
each non-TI spread line contributes three pairs. This contradicts
the five non-TI lines in any of the four spreads.

In both cases \(M\) is nonscalar, of trace zero (each \(J_i\)
has characteristic polynomial \((t^2+t+1)^2\)).
The nonzero eligible \(f\)'s lie in the two eigenspaces of the
dual operator. Their dimensions sum to at most four.
For nonscalar \(M\), the only way to have more than seven such
vectors is to have dimensions \(3\) and \(1\), which would
give trace one. Hence there are at most seven.
\end{proof}

\begin{lemma}\label{lem:block}
Let \(B\) be a block containing either a line of \(A\) or
four points of \(A\) with no three collinear. The polarized
hyperplanes through \(B\) have normals among the zero and one
eigenvectors of a nonscalar, trace-zero operator on \(B^\circ\).
There are at most seven nonzero eligible normals. If there are
seven, they are the nonzero part of a three-dimensional
eigenspace. If there are six, they consist of two pencils
of three.
\end{lemma}
\begin{proof}
In either case choose the indicated zero-sum subset of
three or four points. In the quartet case this follows
because the sum of all seven points in \(B\) is zero and
the complement of a four-point cap in a binary plane is a
line. For each chosen \(P\), \(B/P\) is an \(\F_4\)-line, so
\(J_P\) induces multiplication on \(V/B\). The induced line
spreads on \(V/B\) are disjoint. A common line would lift to
a \(5\)-space with two foci, since for each \(P\) its inverse
image in \(V/P\) is a two-dimensional \(\F_4\)-subspace.
Apply \eqref{eq:rows} and the proof of Lemma~\ref{lem:spread}
to the sum of the induced multiplication operators on the
dual of \(V/B\). The claims for six and seven follow by
counting the nonzero vectors of the two eigenspaces.
\end{proof}

\begin{lemma}\label{lem:lineop}
Suppose \(L\) is a line of alpha-points in the unique design block
\(B\) containing it. There is a nonscalar linear operator on
\(E=L^\circ\subset V^*\) such that the normals of the polarized
hyperplanes through \(L\) lie in its zero and one eigenspaces.
Its restriction to \(B^\circ\) is nonscalar and has trace zero.
Here \(U^\circ\) denotes the annihilator of \(U\).
\end{lemma}
\begin{proof}
For each of the three points \(P\) of \(L\), let \(J_P\) be
multiplication by a primitive element of \(\mathbb F_4\) in the
derived Desarguesian spread on \(V/P\). It preserves the spread
member \(B/P\). Write \(J_P^* f=fJ_P\) for \(f\in P^\circ\).
For \(f\in E\) and \(v\) a point of \(L\), the term
\((J_v^*f)(v)\) vanishes. For the other two points \(P\) of \(L\),
the nonzero vector \(v+P\) is mapped by \(J_P\) to a vector
of \(B/P\) outside \(L/P\). Both terms therefore equal \(f(b)\)
for any \(b\in B\setminus L\). Consequently
\(Mf=\sum_{P\in L}J_P^*f\) lies in \(E\).

For a polarized hyperplane use \eqref{eq:rows}.
Summing over the three nonzero vectors of \(L\) gives zero.
Thus \(Mf\) is zero or \(f\). On \(B^\circ\), the operator
is the sum from the proof of Lemma~\ref{lem:spread}, with
three induced multiplication operators on the dual of \(V/B\).
That sum is nonscalar and has trace zero.
\end{proof}

\section{Excluding 26 or more alpha-points}\label{sec:large}

\subsection{The geometric reduction}
Suppose \(n\ge27\). If a block \(B\) contains an \(\alpha\)-line
or at least four alpha-points, then Lemma~\ref{lem:block} gives
at most seven eligible polarized normals. By \eqref{eq:pencil},
\[
  7\cdot27+8\cdot3\le 7n+8a(B)
  \le 7\cdot17+8\cdot11=207,
\]
which is impossible. Thus \(A\) is a \emph{cap} (it contains
no complete line) and every block contains at most three
points of \(A\).

The case \(n=26\) needs one more count. For a block as above,
\(182+8a(B)\le207\) implies \(a(B)=3\), and the sum \(206\)
requires all seven eligible normals. Their hyperplanes pass
through a common \(4\)-space \(T\). The sum over these seven
hyperplanes is \(78+4a(T)\), between \(118\) and \(119\), so
it equals \(118\). Six of them contain \(17\) alpha-points
and just one contains \(16\). There is a pencil of three
avoiding this exceptional hyperplane: choose a two-dimensional
subspace of the three-dimensional eigenspace that avoids
the exceptional normal. The pencil has sum \(51\), but
\eqref{eq:pencil} makes the sum even. Thus \(A\) is again
a cap with at most three points in a block.

The following count will also be used for \(n=24,25\). Under
these same two conditions, a hyperplane with \(17\) alpha-points
is impossible. Its focal set equals its set of alpha-points,
by Lemma~\ref{lem:local-summary}, and at most four are pure
(they form a cap in a TI plane). Thus there are at least
\(26\) non-TI blocks. If their number is \(b\), counting
incidences with the \(17\) foci gives
\(85\le b+3(45-b)\), forcing \(b\le25\).
We obtain \(a(H)\le16\) for every \(H\).

\subsection{From caps to short codes}\label{sec:code}
For a spanning point set, use its vectors as generator columns.
A linear functional \(f\ne0\) gives a codeword of weight
\(n-a(\ker f)\), so the minimum distance is \(n-\max_H a(H)\).
With \(n\ge29\) and \(\max_H a(H)\le16\), any \(29\) columns
would give a binary \([29,7,\ge13]\) code: its rank is seven
because no hyperplane contains all the chosen points. A parity
coordinate and a zero coordinate give a \([31,7,\ge14]\)
code, excluded by \cite{Tilborg}. The same observation
rules out \(d\ge13\) at \(n=27,28\).

The remaining possibilities are summarized below. An exact
residual check means that we classify the possible caps in a
maximum hyperplane section and test their focal incidences.
A cap-lift check instead rules out extending the residual to
a cap in dimension seven. Details of both are in
Appendix~\ref{app:computation}.
\[
\begin{array}{ccl}
\toprule
 n&d&\text{exclusion}\\\midrule
 28&12&\text{cap lifts, then a polarity check on the unique cap}\\
 27&11,12&\text{residual filters and cap lifts}\\
 26&10&\text{required lines in the 16-point residual}\\
 26&11&\text{cap lifts}\\
 26&12&\text{two residuals and the Hamming bound}\\\bottomrule
\end{array}
\]
For \(n=26\), Griesmer excludes \(d\ge13\) and the residual
at \(d=12\) is a \([14,6,6]\) code. Its residual would be a
\([8,5,\ge3]\) code, impossible since \(2^5(1+8)>2^8\).
This explains the last row; Appendix~\ref{app:large} gives
the data and the remaining exclusions. Hence \(n\le25\).

\section{The cases of 24 and 25 alpha-points}\label{sec:24}
\begin{proposition}\label{prop:cap24}
For \(24\le n\le25\), the set \(A\) is a cap and every block
contains at most three points of \(A\).
\end{proposition}
\begin{proof}
If a line \(L\) lies in \(A\), the \(31\) hyperplanes through it
have total intersection size \(15n+48\). By Lemma~\ref{lem:lineop},
if neither eigenspace has dimension four then at most ten normals
are eligible (eigenspace dimensions at most three and sum at most five).
This gives a total at most \(10\cdot17+21\cdot11=401\), below
\(15\cdot24+48=408\). Otherwise the normals in the
four-dimensional eigenspace give the \(15\) hyperplanes
through a \(3\)-space \(U\) containing \(L\).
Their total is \(7n+8|A\cap U|\le7n+56\).
At most one of the other \(16\) normals is an eigenvector,
so the total is at most \(7n+56+16\cdot11+6=7n+238\),
again below \(15n+48\). Hence \(A\) is a cap.

If a block \(B\) contains at least four points of \(A\), it
contains exactly four, summing to zero. The \(15\)
hyperplanes through it have total \(7n+32\), at least \(200\).
By Lemma~\ref{lem:block}, the polarized normals belong to the
eigenspaces of a nonscalar trace-zero operator in dimension four.
At most five eligible normals would give a total at most \(195\).
If there are seven, they form the nonzero part of a
three-dimensional eigenspace, so the seven hyperplanes
go through a \(4\)-space \(T\supset B\).
Their sum is \(3n+4|A\cap T|\le3n+32\) (a binary cap in dimension
four has at most eight points, by pairing points by translation by
any cap point). Including the other eight hyperplanes gives at most
\(3n+120<7n+32\). The only remaining case is six eligible normals,
as two pencils of three. If \(n=25\), the total is at most
\(6\cdot17+9\cdot11=201<207\). If \(n=24\), each pencil
has an even intersection sum, hence at most \(50\). The total
is then at most \(100+9\cdot11=199<200\).
\end{proof}

The count in Section~\ref{sec:large} now gives \(a(H)\le16\)
also for \(n=24,25\). Hence \(d\ge n-16\); Griesmer excludes
\(d\ge12\). If \(d=11\), the residual has dimension six,
distance at least six and length at most fourteen.
Length below fourteen fails Griesmer, and at length fourteen
we again get an impossible \([8,5,\ge3]\) second residual.
The five pairs left are
\[
  (n,d)=(24,8),(24,9),(24,10),(25,9),(25,10).
\]
In each the required-line test excludes every possible
residual (Table~\ref{tab:cases}). Thus \(n\le23\).

\section{The last case: twenty-three alpha-points}\label{sec:23}

Suppose \(n=23\). The line-operator argument just used has
one borderline case: a four-dimensional eigenspace can now
account for exactly the required incidence sum. Resolving this
case is where the geometry inside its common \(3\)-space matters.

\begin{proposition}\label{prop:cap23}
If \(n=23\), then \(A\) is a cap.
\end{proposition}
\begin{proof}
Assume \(L\) is a line of alpha-points and use Lemma~\ref{lem:lineop}.
The sum of intersection sizes in its \(31\) hyperplanes is \(393\).
Since each contributes at most \(17\) if polarized and at most
\(11\) otherwise, at least nine eligible normals are needed.
If no eigenspace has dimension four, the two eigenspaces must
then have dimensions three and two. The seven hyperplanes
through the \(4\)-space \(T\) annihilating the
three-dimensional eigenspace have total intersection size at
least \(393-3\cdot17-21\cdot11=111\).
Their sum is \(69+4|A\cap T|\), so it is at least \(113\)
and \(|A\cap T|\ge11\). Since \(113>7\cdot16\), one of
these hyperplanes has \(17\) alpha-points.
This is excluded by the dense-section check in Appendix~\ref{app:dense}.

If there is a four-dimensional eigenspace, there cannot also be
a one-dimensional opposite eigenspace. Otherwise the invariant
hyperplane \(B^\circ\subset L^\circ\) would split between the
eigenspaces as \(4+0\) or \(3+1\). Its restriction would then
be scalar or have nonzero trace, both contrary to
Lemma~\ref{lem:lineop}. Therefore only the fifteen hyperplanes
through a \(3\)-space \(U\supset L\) have eligible normals.
Together they contribute at most \(7\cdot23+8\cdot7=217\).
The other sixteen contribute at most \(16\cdot11=176\).
Exactly \(393\) is needed, so \(U\) consists of alpha-points
and all sixteen hyperplanes through \(L\) but not \(U\) have
exactly eleven. At least nine hyperplanes through \(U\) are
polarized, since \(217>8\cdot17+7\cdot11\).
For any other line \(L'\le U\), these nine normals in
\(U^\circ\) are eigenvectors of the operator for \(L'\).
If they lie in both eigenspaces and neither contains
\(U^\circ\), there are at most eight such vectors:
the two intersections with \(U^\circ\) have dimensions
at most three and sum at most four. The same bound holds
if just one eigenspace meets \(U^\circ\) properly.
Thus \(U^\circ\) is itself an eigenspace. The same count for
\(L'\) gives eleven alpha-points in all its hyperplanes not
containing \(U\). Every hyperplane not containing \(U\)
meets it in one of these seven lines, so all such hyperplanes
contain eleven alpha-points.

For a linear functional \(f\) nonzero on \(U\), the
sum of \((-1)^{f(x)}\) over \(x\in A\) is
\(11-(23-11)=-1\). Adding the origin makes this sum zero.
The only characters left in the Fourier expansion of the
indicator of \(A\cup\{0\}\) are then those constant on each
coset of \(U\). Thus the indicator is constant on these
cosets, and \(A\cup\{0\}\) is a union of \(U\)-cosets. There are exactly three such cosets, including
\(U\); they span a space of dimension at most five,
contradicting that \(A\) spans \(V\).
\end{proof}

\subsection{Proving the main theorem}

It remains to exclude caps of size \(23\). We first exclude
maximum hyperplane intersections of size \(17\) and \(16\);
these are residuals at weights six and seven, respectively.
The first two rows for \(n=23\) in Table~\ref{tab:cases}
use only the required-line test, without any restriction on
the number of alpha-points per design block. Thus \(a(H)\le15\).

If some block contains a four-point cap, its fifteen
hyperplanes have intersection sum \(7\cdot23+32=193\).
Lemma~\ref{lem:block} now gives at most \(7\cdot15+8\cdot11=193\).
Equality requires seven eligible normals, hence seven
hyperplanes on a fixed \(4\)-space \(T\). Since a cap in a
binary \(4\)-space has at most eight points, their sum plus
the remaining eight terms is at most \(3\cdot23+4\cdot8+8\cdot11
=189\), a contradiction. So every block contains at most
three alpha-points.

The minimum distance is at least eight. At distances eight
and nine, the residual cases in Table~\ref{tab:cases} exclude
all possibilities; the distance-nine row has the same
residual input as \((24,10)\). At distance ten, a residual
would be a \([13,6,5]\) code, and its residual would violate
the Hamming bound at \([8,5,\ge3]\). At distance eleven,
the first residual already fails Griesmer, as do
distances twelve and above for the original length.
This excludes \(n=23\), proving Theorem~\ref{thm:22}.

\paragraph{Scope of the result.}
Theorem~\ref{thm:22} gives only an upper bound. It does not
assert that \(22\) can be attained, that an \(\alpha\)-point
must exist, or that a binary \(q\)-Fano plane exists.

\section*{Disclosure of generative AI use}
OpenAI's ChatGPT was used as a research and writing aid. It helped
explore proof strategies and develop parts of the mathematical
arguments, and was used to write and test the C++ and Python programs
that reproduce the finite checks. It also assisted with drafting and
revising the manuscript. The manuscript was revised in response to a
simulated technical review focused on mathematical correctness,
reproducibility, and exposition. No external referees participated in
that exercise. The author takes responsibility for the final
manuscript, including its mathematical claims and computational results.

\section*{Statements and Declarations}
\paragraph{Data availability.}
No external dataset is required. The finite inputs can be
generated from the specifications in Appendix~\ref{app:computation}.
The manuscript source bundle contains the verification programs
and a script that regenerates and checks the reported counts.
A companion Lean 4 artifact~\cite{BraunLean} proves soundness of
the search and rechecks the dense-section exclusion of
Appendix~\ref{app:dense} for the three normalized inner sets
and the \(63\) polarity representatives using native evaluation.
The reduction to these representatives and the remaining parts
of the proof are not formalized in that artifact.

\appendix
\section{At most seventeen spanning foci}\label{app:foci}
The argument starts from Kurz's spanning bound of \(19\) foci
\cite[Theorem~6.10]{Kurz}. We treat \(19\) and \(18\) separately.
The core of both cases is a count of nonsingular point incidences:
many focal points force the same quadratic form to describe
the points used by their totally isotropic blocks.
\subsection{Nineteen foci}
We work with an abstract hyperplane section in the sense of
\cite[Definition~3.1]{Kurz}: a set of planes (called blocks) in
a binary \(6\)-space \(H\), with no repeated line and with five
blocks through every point. It has \(45\) blocks. Suppose the
focal set \(F\) spans \(H\) and has size \(19\).
Kurz's Lemma~5.3 gives a nondegenerate alternating form
\(\langle\cdot,\cdot\rangle\) with the \(\beta\)-flat at each
focus \(P\) equal to \(P^\perp\). A subspace is called TI if
this form vanishes on it. Let \(F_0\) consist of the foci
on no non-TI block.

\begin{proposition}\label{prop:local}
The set \(F_0\) consists of six or seven points of a TI plane \(W\)
which is not a block. Each of the seven lines of \(W\) lies in a
different TI block of \(H\). Every TI block of \(H\) meets \(F_0\),
every non-TI block has exactly one focus, and every focus outside
\(W\) lies on exactly two non-TI blocks. No block containing a line
of \(W\) contains a focus outside \(W\).
\end{proposition}
\begin{proof}
Write \(m\) for the number of non-TI blocks, and \(a=|F_0|\).
Kurz shows that a non-TI block contains at most one focus and,
if it contains one, it is the radical point of the block
\cite[Lemma~5.4]{Kurz}. Each focus outside \(F_0\) lies on at least
two non-TI blocks by parity \cite[Lemma~5.5]{Kurz}. Thus
\(m\ge2(19-a)\). Also \(F_0\) is pairwise orthogonal and hence lies
in a TI plane \cite[Lemma~5.6]{Kurz}, so \(a\le7\).

A non-TI block contains four non-TI lines, all disjoint from \(F\).
In \(H\) there are \(336\) non-TI lines, with \(16\) through every
point: for a given point its \(32\) nonorthogonal partners give
two partners per non-TI line. Write \(e\) for the number of
nonorthogonal pairs in \(F\), and \(t\) for the number of non-TI
lines wholly in \(F\). Inclusion--exclusion counts
\(336-16\cdot19+e-t=32+e-t\) non-TI lines disjoint from \(F\).
Every orthogonal pair in \(F\) lies in a TI block of \(H\):
for a focus \(P\), its five blocks in \(H\) partition \(P^\perp\)
away from \(P\); a block with two foci is TI.
With \(k_B=|B\cap F|\) on TI blocks, we obtain
\[
 4m+\sum_{B\ {\rm TI}}\binom{k_B}{2}\le 32+\binom{19}{2}=203.
\]
There are \(45\) blocks in \(H\), five through each point, so
\(\sum_{B\ {\rm TI}} k_B\ge 95-m\).
Using \(\binom{k}{2}\ge3k-6\) for nonnegative integers \(k\)
gives \(7m\le188\), hence \(m\le26\) and \(a\ge6\).

Now let \(W=\langle F_0\rangle\). If it were a block, at least
\(4a+1\) TI blocks would meet \(F_0\), since all the other
blocks meet \(W\) in at most one point. This contradicts
\(45-m\le7+2a\). Thus \(W\) is not a block. The repeated incidences
in the count \(5a\) of blocks through points of \(F_0\) come only
from blocks meeting \(W\) in a line. As no line is repeated and
all seven lines of \(W\) meet \(F_0\), the total excess is at most
\(\sum_{L'\le W,\ \dim L'=2}(|L'\cap F_0|-1)=3a-7\).
So at least \(2a+7\) TI blocks meet \(F_0\).
Together with \(m\ge38-2a\), this forces equality in both counts.
In particular the seven line incidences occur and every non-TI
block has a focus. All foci outside \(F_0\) lie on exactly
two non-TI blocks.

For a focus \(Q\notin W\), the section \(W\cap Q^\perp\) is a
line, since \(W=W^\perp\). The three TI blocks through \(Q\) each
meet \(F_0\), and their intersections with \(W\) are disjoint as
point sets (the blocks share \(Q\notin W\)). They must meet the
three points of \(W\cap Q^\perp\) in singletons. This proves the
last assertion.
\end{proof}

\begin{theorem}\label{thm:local}
If the focal points of a binary hyperplane section span its
underlying \(6\)-space, then there are at most \(18\) focal points.
\end{theorem}
\begin{proof}
Kurz's spanning bound allows at most \(19\) foci, so assume
there are \(19\) and apply Proposition~\ref{prop:local}.
Fix a TI complement \(U\) of the TI plane \(W\) in \(H\):
\(H=U\oplus W\), with \(U,W\) paired nondegenerately by the form.
For each nonzero \(x\in U\), put
\[
 L_x=\{w\in W:\langle x,w\rangle=0\}.
\]
It is a line of \(W\), and every line of \(W\) occurs in this way.
The unique block containing \(L_x\) is TI and is not equal to
\(W\). Thus its four points outside \(W\) form a coset of
\(L_x\) in the affine coset \(x+W\). Let \(E_x\) denote
the remaining four points of \(x+W\). By Proposition~\ref{prop:local}
all foci outside \(W\) lie in these sets. The function
\(Q_0(x+w)=\langle x,w\rangle\) is constant on \(E_x\).
Denote its value by \(f(x)\), and let \(f(0)=0\).

We show \(f\) is linear on \(U\). Take distinct nonzero \(x,y\)
in \(U\) and let \(P\) be the unique point of \(W\) orthogonal
to both. Suppose first \(P\in F_0\). The three blocks through
the lines of \(W\) on \(P\), together with two more TI blocks
through \(P\), are the five blocks through \(P\) in \(H\).
Each of the latter two projects onto \(\langle x,y\rangle\)
along \(W\): its intersection with \(W\) is \(P\), and it
lies in \(P^\perp\). In the cosets \(x+W,y+W,(x+y)+W\),
its points lie in \(E_x,E_y,E_{x+y}\), respectively, since
the blocks through \(L_x,L_y,L_{x+y}\) already use the other
four points of each coset and share \(P\) with the block under
consideration. Sharing another point would repeat a line.
Choose two vectors of one of the latter two TI blocks
projecting to \(x,y\). They pair to zero, so the quadratic identity
for \(Q_0\) gives \(f(x+y)=f(x)+f(y)\).

There is at most one line of \(U\) for which this argument
does not apply, since at most one point of \(W\) is missing from \(F_0\).
For \(x,y\) on such a line, choose \(z\) outside their span and
apply the established additivity to \((x,z)\), \((y,z)\),
and \((x+z,y+z)\). These three pairs span other lines, and
give \(f(x+y)=f(x)+f(y)\) on the exceptional line as well.

The quadratic form \(Q(x+w)=\langle x,w\rangle+f(x)\)
has the given symplectic form as its polar form. Its singular
points (the nonzero vectors where \(Q=0\)) are exactly the seven
points of \(W\) and the \(28\) points of the sets \(E_x\).
Every TI block through a focus outside \(W\) is totally
singular: by Proposition~\ref{prop:local} it meets \(W\) in
a point \(P\in F_0\), and the preceding argument with the
three blocks through the lines of \(W\) on \(P\) puts all
its other points into the sets \(E_x\).

For a focus \(r=x+w\) outside \(W\), exactly \(19\) singular
points lie in \(r^\perp\). In fact \(v=y+z\) with \(y\in U\),
\(z\in W\) must satisfy
\[
  \langle y,z\rangle=f(y),\qquad
  \langle x,z\rangle=\langle y,w\rangle.
\]
There are four solutions for \(z\) when \(y=0\), four when \(y=x\)
(since \(r\) is singular), and two for each of the other six values.
This counts \(20\) vectors including zero. The three TI blocks
through \(r\) already use \(1+3\cdot6=19\) distinct singular
points in \(r^\perp\), so each of the two remaining blocks through
\(r\) uses six nonsingular points. The at least twelve foci outside
\(W\) therefore account for at least \(24\) distinct non-TI blocks,
since a non-TI block contains at most one focus. These blocks require
at least \(24\cdot6=144\) incidences with nonsingular points.
There are only \(63-35=28\) such points in \(H\), each on
five blocks, giving at most \(140\) incidences. This is impossible.
\end{proof}

\subsection{Eighteen foci}
\begin{proposition}\label{lem:18}
In a spanning section with \(18\) foci, the foci on no non-TI block are at least
four points of a TI plane which is not a block.
\end{proposition}
\begin{proof}
Kurz's form is again nondegenerate by \cite[Lemma~5.3]{Kurz}.
Use the pair and line counts of Proposition~\ref{prop:local},
now with \(18\) foci in place of \(19\). They give
\[
 4m+\sum_{B\ {\rm TI}}\binom{k_B}{2}
 \le 336-16\cdot18+\binom{18}{2}=201,\qquad
 \sum_{B\ {\rm TI}}k_B\ge 90-m.
\]
Thus \(7m\le201\) and \(m\le28\).
Since \(m\ge2(18-a)\), we have \(a\ge4\), so the pairwise
orthogonal points of \(F_0\) span a TI plane \(W\).

If \(W\) were a block, at least \(4a+1\) TI blocks would
meet \(F_0\). Then \(45-m\ge4a+1\) and \(m\ge36-2a\) force
\(a=4\), \(m=28\), and equality in both inequalities.
Every TI block would meet \(F_0\), and every focus outside \(W\)
would be on precisely three TI blocks. Their intersections with
\(W\) would be three distinct points of \(F_0\), filling the
line \(Q^\perp\cap W\) for each focus \(Q\notin W\).
A \(4\)-set in a binary plane contains at most one line.
The foci outside \(W\) would therefore all belong to one nonzero
affine coset of \(W\), which has only eight points. There are at
least \(18-7=11\) such foci, a contradiction.
\end{proof}

Suppose now that a spanning section has \(18\) foci. Retain the
notation \(F,F_0,W,U,Q_0\) used above and set \(a=|F_0|\).
Call a TI block \emph{anchored} if it meets \(F_0\).
For \(P\in F_0\), its three lines in \(W\) are covered by three
different TI blocks, since \(W\) is not a block.
The other two TI blocks through \(P\) meet \(W\) just in \(P\).
Let \(h\) denote the number of unanchored TI blocks, and let \(a_4\)
count the foci that lie on four non-TI blocks. By the parity
lemma of Kurz, every focus outside \(F_0\) is on two or four
non-TI blocks. Hence
\begin{equation}\label{eq:m18}
 m\ge 36-2a+2a_4 .
\end{equation}

For each \(x\ne0\) in \(U\) such that \(L_x\) meets \(F_0\),
define \(E_x\) and \(f(x)\) as in the proof of
Theorem~\ref{thm:local}. The line equation \(f(x)+f(y)+f(x+y)=0\)
holds whenever the common annihilator of \(x,y\) in \(W\)
belongs to \(F_0\). To see when these equations force linearity,
consider the seven line sums of a function on the nonzero
vectors of \(U\). At each point of \(U\), the sum of the three
line sums through it is the sum of all seven function values.
Thus a support of one or two nonzero line sums is impossible,
and a support of three must be a pencil of concurrent lines:
in the latter case the constant parity is odd (sum over all
seven points), so all seven points are covered, which requires
concurrency. Under the correspondence with their annihilator
points in \(W\), three such lines correspond to a line of \(W\).

We will use two facts about the quadratic form
\(Q(x+w)=\langle x,w\rangle+f(x)\) once \(f\) is linear.
A TI block has either zero or four nonsingular points, because
\(Q\) restricts to a linear functional there. If \(r\) is singular,
then its perp contains \(12\) nonsingular points. For \(r\notin W\)
this follows from the count in Theorem~\ref{thm:local}; for
\(r\in W\), the three nonzero cosets of \(W\) in \(r^\perp\)
each have four nonsingular points. If \(r\) is nonsingular,
then its perp contains \(16\) nonsingular points, including \(r\).
In the same equations as before, the case \(y=x\) now has no
solutions, and all other cases are unchanged. A focus \(r\)
has all five of its blocks in \(r^\perp\), and they partition
the points of its perp other than \(r\).

\begin{theorem}\label{thm:18}
A binary hyperplane section whose focal points span the underlying
space has at most \(17\) focal points.
\end{theorem}
\begin{proof}
By Theorem~\ref{thm:local}, it suffices to exclude \(18\) foci.
Proposition~\ref{lem:18} gives \(4\le a\le7\) and \(W\) not a block.
There are two cases.

\smallskip
\noindent\textit{Case 1: every line of \(W\) meets \(F_0\).}
All \(f(x)\) are defined. A nonzero support for the line sums
must be contained in the lines indexed by \(W\setminus F_0\),
a set of at most three points and not a line when it has size three.
The preceding argument shows that \(f\) is linear.
There are \(7+2a\) anchored TI blocks: seven through the lines
of \(W\), and two meeting \(W\) in each point of \(F_0\).
The latter are totally singular because their points off \(W\)
lie in the corresponding \(E_x\). By \eqref{eq:m18},
\(h+2a_4\le2\).

No point \(r\in W\setminus F_0\) is focal. The three TI blocks
through the lines of \(W\) on \(r\) already use all \(12\)
nonsingular points of \(r^\perp\); if \(r\) were focal, the two
other blocks through it would have only singular points, so
would be TI. This would put \(r\) in \(F_0\).
A nonsingular focus outside \(W\) is on one anchored TI block,
the block through \(L_x\) for its coset \(x+W\). If it is on
four non-TI blocks, it is the unique such focus and \(h=0\).
Otherwise it is on two non-TI blocks and requires two
unanchored TI blocks. Since two blocks meet in at most one
point, there is in all cases at most one nonsingular focus.

Let \(N\) count singular foci outside \(W\). Their perps give
\(12N\) incidences with nonsingular points through the blocks
at these foci. The seven anchored blocks through lines of \(W\)
contain no singular point outside \(W\) and use \(28\)
nonsingular incidences. The remaining blocks use at most
\(5\cdot28-28=112\). In the count \(12N\) a nonsingular point
on a block is repeated only if the block contains several
singular foci. A non-TI block has at most one focus; an anchored
TI block not containing a line of \(W\) is totally singular.
Each unanchored TI block with nonsingular points has four of
them and at most three singular foci, giving at most eight
extra incidences. Thus \(12N\le112+8h\le128\).
If \(a\le6\), or if there is no nonsingular focus, then \(N\ge11\),
a contradiction. The remaining possibility is \(a=7\) and \(N=10\).
Every singular point outside \(W\) is then already in three
anchored TI blocks: for a singular point of \(x+W\) they are
the unique blocks through it and each of the three points in
\(L_x\). These blocks exist since each such point is focal
and the singular point is in its perp. They are distinct
since none is the block of \(L_x\).
A focus outside \(W\) has at most three TI blocks, so there is
no repetition in \(12N\) from unanchored blocks. This gives
\(120\le112\), impossible.

\smallskip
\noindent\textit{Case 2: a line \(W_0\) of \(W\) is disjoint from \(F_0\).}
Then \(a=4\), \(F_0=W\setminus W_0\) as point sets, and
\eqref{eq:m18} and \(m\le28\) force \(m=28\), \(a_4=0\).
All foci outside \(F_0\) lie on exactly two non-TI blocks,
and each non-TI block has one focus.
Write \(x_0\) for the nonzero vector with \(L_{x_0}=W_0\).
There are six anchored blocks through lines of \(W\),
and eight other anchored TI blocks, two for each point of \(F_0\).
Thus there are three unanchored TI blocks.
The six defined values of \(f\) extend linearly:
assign either value to \(f(x_0)\), and a nonzero support of the
line sums must be the pencil indexed by the points of \(W_0\).
Changing \(f(x_0)\) changes exactly those three sums, so
one choice yields a linear \(f\). The eight anchored blocks
meeting \(W\) in a point are then totally singular by the
same projection argument, since their projections avoid \(x_0\).
The six line blocks use \(24\) nonsingular incidences.

Call the six nonzero cosets other than \(x_0+W\) regular.
Let \(h_n\) count the unanchored TI blocks with nonzero
restriction of \(Q\); let \(b=|F\cap W_0|\), \(E\) count the
regular nonsingular foci, and \(N\) count all singular foci
outside \(W\). A focus in \(W_0\) is on two anchored TI blocks
through lines of \(W\), using eight nonsingular points in its
perp. It requires a third TI block, which is unanchored and
must be totally singular. Otherwise this block would use the
four remaining nonsingular points in the perp, and its two
non-TI blocks would be totally singular, a contradiction.
Hence \(b>0\) implies \(h_n\le2\).
A regular nonsingular focus is on one anchored TI block and
two unanchored TI blocks with nonzero \(Q\) restriction. Hence
\(E\le\binom{h_n}{2}\), since any given pair of blocks meets
in at most one point. A focus in \(x_0+W\) is on no anchored
TI block. If such a focus exists it is on all three unanchored
TI blocks, so it is unique in that coset and \(E=0\):
the intersections of those blocks are already used.
If this focus is nonsingular, then \(h_n=3\), \(b=0\),
and \(N=13\). Otherwise \(N=14-b-E\).

Count nonsingular incidences as in Case~1. Each of the \(N\)
singular foci requires \(12\). Each regular nonsingular focus
requires eight more among its two non-TI blocks: of the \(15\)
other nonsingular points of its perp, its three TI blocks use
nine, leaving six, and the focus itself contributes twice.
These incidences do not overlap the count through singular
foci, since a non-TI block contains at most one focus.
The six anchored line blocks use \(24\) incidences disjoint
from the chosen counts. Their points outside \(W\) are
nonsingular, and the count through regular nonsingular foci
uses only non-TI blocks. Repetition in the count through
singular foci is possible only in the \(h_n\) unanchored
TI blocks with nonzero \(Q\) restriction, at most eight per
block. Therefore
\[
 12N+8E\le 140-24+8h_n=116+8h_n.
\]
If \(b=0\), the left side is at least \(156\) (also in the
exceptional nonsingular case) and the right side is at most \(140\).
If \(b=1\) or \(2\), then \(h_n\le2\), \(E\le1\), and the
left side is at least \(140\), but the right side is at most \(132\).
Thus \(b=3\), and then \(h_n=2\): otherwise \(E=0\) and
\(132\le124\). The unique totally singular unanchored TI block
contains all three foci of \(W_0\), so its points outside \(W\),
if any, lie in \(x_0+W\).

Each regular singular focus is on exactly two anchored TI
blocks. Indeed its \(L_x\) contains two points of \(F_0\),
and the blocks joining it to these two foci meet \(W\) in
just one point each. Thus its third TI block must be one of
the two unanchored TI blocks with nonzero \(Q\) restriction.
These have at most six singular points in total, but there are
at least \(N-1\ge9\) regular singular foci. This is the final
contradiction.
\end{proof}

\section{Reproducing the finite checks}\label{app:computation}

All finite tests use binary vector arithmetic and integer
counts. A vector \((v_0,\dots,v_{k-1})\) is represented by
the integer \(\sum_i 2^i v_i\), and addition is bitwise XOR.
The descriptions below include the search space, the exact
conditions for pruning, and the expected output. Faster
implementations can use any equivalent enumeration order.

\subsection{Two enumeration routines}\label{app:routines}
\paragraph{Residual cap enumeration.}
If a binary \([n,k,d]\) code has a word of weight \(w<2d\),
deleting its support leaves a \([n-w,k-1,\ge d-\lfloor
w/2\rfloor]\) code. The kernel consists of the zero word and
the chosen word; two lifts of a nonzero residual word of
weight \(r\) have weights summing to \(w+2r\). In cap
coordinates the operation takes a hyperplane section and
the result is again a cap. At a minimum word of weight
\(e\) the residual lower distance is \(\lceil e/2\rceil\).

To generate all rank-five caps of length \(m\), start with
the five coordinate vectors, because a basis may be sent
to them by a linear map. Choose the additional \(m-5\)
vectors from those of weight at least three. Keep precisely
the choices with no triple \(x,y,x+y\) and with all nonzero
evaluation weights at least the required minimum.
Merge equivalent sets by taking a fixed basis from one
set, trying all ordered independent image tuples in the
other, and comparing the resulting image set.

To lift a cap \(R\subset\F_2^k\), take
\[
          (R,0)\ \cup\ (Y,1),\qquad Y\subset\F_2^k.
\]
We may assume \(0\in Y\) by a shear. The cap condition is
\(y+y'\notin R\) for distinct \(y,y'\in Y\). Write \(r_u\)
and \(t_u\) for the weights of a nonzero functional \(u\)
on \(R\) and \(Y\). The two extensions of \(u\) to the lift space evaluate
on the lift with weights \(r_u+t_u\) and
\(r_u+|Y|-t_u\). Thus the lift has distance at least \(d\)
exactly when \(|Y|\ge d\) and
\begin{equation}\label{eq:lift}
             d-r_u\le t_u\le |Y|+r_u-d
             \qquad(u\ne0).
\end{equation}
Generate \(Y\) in increasing order, rejecting any repeated
cap line and pruning only if the remaining candidates cannot
reach an interval in \eqref{eq:lift}. More explicitly, with
\(s\) slots left and \(c_0,c_1\) available points on which
\(u\) evaluates to \(0,1\), the eventual \(t_u\) lies
between its current value plus \(\max(0,s-c_0)\) and its
current value plus \(\min(s,c_1)\). Prune if that interval
misses \eqref{eq:lift}. At a leaf test all intervals,
the cap condition and the specified exact minimum distance
when required. Merge equivalent lifts by the same basis
test. This describes all enumerations in this appendix.

\paragraph{Required-line test.}
Let \(S\) be a designated set of foci in a \(6\)-space.
Enumerate its \(651\) lines, its \(1395\) planes and the
\(2^{15}\) alternating matrices (select the entries
above the diagonal). Retain the \(13{,}888\) matrices of
rank six. For each such form and each proposed block \(U\),
require
\begin{equation}\label{eq:eligible}
          U\subseteq P^\perp\ \Longleftrightarrow\ P\in U
          \qquad(P\in S).
\end{equation}
This holds for an actual block because \(P^\perp\) is a
\(\beta\)-flat. Each line through \(P\) in \(P^\perp\) must
be covered: the five blocks through \(P\) partition the
points there other than \(P\). Let \(D\) be the union of
these required lines over \(P\in S\). The following recursion
starts with no chosen planes, no covered lines and point
degrees zero.
\begin{enumerate}
\item If every line of \(D\) is covered, return success.
\item Select any uncovered required line (prefer one with
fewest available planes).
\item For every eligible plane on that line that repeats no
covered line and raises no point degree above five: add the
plane, mark its seven lines, and recurse. Restore the state
after each branch. If all branches fail, return failure.
\end{enumerate}
The test rejects only on necessary conditions; it does not
try to complete a full section at a successful leaf.
The implementation also rejects if the eligible planes
cannot furnish five at a point or cannot reach all of a
focus's perp. These shortcuts can be omitted. The implementation
records budget exhaustion separately and the replay script
rejects any log with such an event. No reported exclusion relies
on a node budget or a time limit.

\paragraph{Optional parity and degree screen.}
Use this screen only when \(S\) is a cap with at most three
points per block. Let \(m=|S|\), \(b\) be the number of
non-TI blocks, and \(a\) the number of pure points in \(S\).
Then \(b\ge 2(m-a)\), \(a\le4\), and every point with
at least seven orthogonal neighbors in \(S\) must be pure:
an impure point is on at most three TI blocks, each
contributing at most two such neighbors. The pure points
are pairwise orthogonal. Count the points with odd degree
\(o\) in the orthogonality graph on \(S\). TI blocks with
three points contribute degree two to each of their points,
so only TI blocks with exactly two points affect parity.
Indeed, orthogonal foci \(P,Q\) determine a required line
in \(P^\perp\), so lie on a common block. That block must be TI
because it contains both foci. Each TI block containing exactly
two points of \(S\) has deficit one from the capacity three.
The total deficit is at most \(3(45-b)-(5m-b)\). Therefore
\begin{equation}\label{eq:odd}
                o\le 2(135-9m+4a).
\end{equation}
For the screen, try every pairwise orthogonal subset of \(S\)
of size at most four containing all forced pure points,
and retain a form if some subset satisfies \eqref{eq:odd}.

\subsection{Residuals for sizes 23 through 26}\label{app:table}
For each row in Table~\ref{tab:cases}, put \(m=n-d\). The
listed range of \(e\) is the possible minimum distance of
the rank-six section. Its lower limit is \(\lceil d/2\rceil\);
the upper limits follow from Griesmer and the impossibility
of \([16,6,7]\) and \([17,6,8]\). The former gives a second
residual \([9,5,\ge4]\), as does the latter. Puncturing this
code gives the impossible \([8,5,\ge3]\). Griesmer excludes
\([16,6,8]\) and \([17,6,9]\).
For each \(e\), generate rank-five caps of length \(m-e\)
and minimum distance at least \(\lceil e/2\rceil\);
lift with \(|Y|=e\) and keep exact distance \(e\).
Run the required-line test on the rank-six types. The
last column counts form--type pairs after the optional screen,
or all form--type pairs when the screen is off. No pair
passes the required-line test. The rows \((23,9)\) and
\((24,10)\) are identical, as are \((24,9)\) and \((25,10)\);
each repeated check need only be run once.

\begin{table}[htbp]
\centering
\caption{Exhaustive residual tests. No retained pair passes.}
\label{tab:cases}
\begin{tabular}{@{}c c c r c r@{}}
\toprule
\((n,d)\) & \(m\) & \(e\) & Types & Screen & Pairs tested\\
\midrule
\((23,6)\)&17&\(3,\ldots,7\)&37&off&513856\\
\((23,7)\)&16&\(4,\ldots,6\)&40&off&555520\\
\((23,8)\)&15&\(4,\ldots,6\)&31&on&350\\
\((23,9),(24,10)\)&14&\(5,6\)&3&on&295\\
\((24,8)\)&16&\(4,\ldots,6\)&40&on&23\\
\((24,9),(25,10)\)&15&\(5,6\)&11&on&134\\
\((25,9),(26,10)\)&16&\(5,6\)&19&on&19\\
\bottomrule
\end{tabular}
\end{table}

\subsection{Dense polarized sections}\label{app:dense}

The following check excludes a polarized hyperplane with
at least eleven alpha-points in a fixed \(4\)-space \(T\)
and at least five more outside \(T\).
For the application in Proposition~\ref{prop:cap23},
a section of size \(17\) through \(T\) is guaranteed;
moreover \(69+4|A\cap T|\le119\), so \(|A\cap T|\le12\)
and at least five alpha-points lie outside \(T\).

Normalize \(T=\mathbb F_2^4\times 0\). Choose \(11\)
of its alpha-points; their complement among the \(15\) points
has four members and is equivalent to one of
\(\{1,2,3,4\},\{1,2,4,7\},\{1,2,4,8\}\) in bit coordinates.
Indeed, a rank-four set is a basis, while a rank-three
set has a unique dependency, of length three or four.
For each chosen set, iterate one nonsingular alternating
form per restriction to \(T\). This suffices by Witt's
extension lemma: the identity isometry on \(T\) extends
to an isometry between ambient forms with the same restriction.
The \(63\) restrictions used are all nonzero alternating
forms on \(T\). The zero restriction cannot occur since
a totally isotropic subspace has dimension at most three.
For each form, add up to five points outside \(T\), in
increasing order, testing the required lines after
each addition. As every condition is necessary for an
actual section, rejection is inherited by all extensions.
The numbers of attempted subsets at depths zero through five are
\[
\begin{array}{c|rrrrrr}
\text{complement}&0&1&2&3&4&5\\\hline
1,2,3,4&63&0&0&0&0&0\\
1,2,4,7&63&308&0&0&0&0\\
1,2,4,8&63&132&1368&640&0&0
\end{array}
\]
All branches are rejected, without a budget hit.
This uses only the required-line test, not the degree
and parity filter requiring at most three alpha-points per block.

\subsection{Residuals and lifts for sizes 26 through 28}\label{app:large}
\paragraph{The size \(26\), distance \(11\) case.}
A residual at weight eleven gives \([15,6,\ge6]\);
Griesmer gives exact distance six. Begin with the rank-five
\([9,5,\ge3]\) caps (two types). Lifting with
\((|Y|,d)=(6,6)\) gives one residual type.
Lifting that type with \((|Y|,d)=(11,11)\) gives no cap.

\paragraph{The size \(28\) case.}
Here \(d=12\). We first explain a useful filter on the
\(16\)-point cap in a maximum hyperplane. With \(m=16\),
\eqref{eq:odd} reads \(o\le 8a-18\le14\).
If the vector sum of the cap is zero, every vertex has
odd degree: the number of points in its perp (including
itself) is even. This would give \(o=16\).
Thus the vector sum is nonzero in every \(16\)-point
section. This filter uses just the \(16\) designated foci.

Thus a cap of parameters \([28,7,12]\) gives a cap of parameters
\([16,6,\ge6]\). Its distance is exactly \(6\): Griesmer
excludes distance \(8\), and distance \(7\) would give a residual
\([9,5,\ge4]\) code, whose puncturing violates the radius-one
Hamming bound at length \(8\). Taking a residual at weight \(6\)
therefore gives a cap of parameters \([10,5,\ge3]\).

Begin with the rank-five caps and lift with \((|Y|,d)=(6,6)\)
and then \((12,12)\), applying the nonzero vector-sum filter
to every \(16\)-point section of a lift.
The exact counts are:
\[
\begin{array}{l|r}
\hbox{test} & \hbox{count}\\ \hline
{[10,5,\ge3]}\ \hbox{caps, up to linear equivalence} &3\\
{[16,6,6]}\ \hbox{caps, up to linear equivalence} &6\\
{[16,6,6]}\ \hbox{caps with nonzero column sum, up to equivalence} &3\\
\hbox{last-stage lifts with }0\in Y\hbox{ passing all tests, before merging}&6\\
\hbox{last-stage lifts, up to linear equivalence}&1
\end{array}
\]
To identify the final six lifts, take the eight weight-\(21\)
linear evaluations for each lift as coordinates. They have
rank seven and map its columns bijectively to the weight-six
vectors of length eight. This also verifies their equivalence.

We may therefore use the even-weight subspace of \(\F_2^8\)
and the cap of all \(28\) vectors of weight six. In the
hyperplane \(x_0=x_1\) this cap has \(16\) points, since the
two zero coordinates are either both among \(0,1\) or both
among the remaining six. By Section~\ref{sec:setup} this
section is polarized. Apply the preliminary restrictions
\(o\le14\) and at most four points of orthogonality degree
at least seven.

Encode the eight coordinates by bits numbered \(0,\ldots,7\).
Use the ordered basis \(e_0+e_1,e_2+e_3,\ldots,e_2+e_7\)
of \(H\). Enumerate the \(2^{15}\) alternating forms by the
upper triangular entries in lexicographic order of the pairs
\(i<j\) in this basis (the first pair is the least significant bit).
Discard those whose \(6\times6\) matrix has rank less than six,
then compute the sixteen degrees \(d_P\) and apply the two filters
in the proof. The six remaining encoded forms are
\[
 32737,\quad32738,\quad32740,\quad32744,\quad32752,\quad32767.
\]
For each, \(o=10\), and enumerating the \(\binom{16}{4}\)
four-subsets of \(S\) gives zero pairwise orthogonal subsets.

Since \(o=10\) requires four pure points by \eqref{eq:odd},
the absence of an orthogonal quadruple excludes all six forms.
\paragraph{The size \(27\), distance \(11\) case.}
A residual at weight eleven gives a \(16\)-point cap in a
\(6\)-space of distance at least six. Its distance is six
by the same Griesmer--Hamming argument as before.
For a section with sixteen \(\alpha\)-points the degree and
parity constraints of \eqref{eq:odd} still apply,
whether or not the section has an extra focal point.
In particular its vector sum is nonzero, and in any admissible
form the number \(a\) of pure \(\alpha\)-points is three or
four. It must have a pairwise orthogonal \(a\)-subset containing
every point with \(d_P\ge7\), and satisfy \(o\le 8a-18\).
Applying these conditions to the three nonzero-sum types in
the previous enumeration leaves just one possible
\(16\)-point type. In the bit encoding of \(\F_2^6\) it has
point list
\[
  1,2,4,8,16,7,11,13,19,21,32,35,37,57,58,60.
\]
There are three admissible forms with \(a=3\) for this type,
and none with \(a=4\); the other two types have neither.
Now run the lift algorithm of Appendix~\ref{app:routines} with this residual
and \((|Y|,d)=(11,11)\). It finds \emph{no} cap lift.
This test uses only the cap condition and evaluation weights
once the residual is fixed.

\paragraph{The size \(27\), distance \(12\) case.}
A residual at weight twelve gives a \([15,6,\ge6]\) cap code.
Griesmer excludes distance seven. Taking a further residual
at weight six gives a \([9,5,\ge3]\) cap code.
Repeat the same enumeration, beginning with five coordinate
points and four additional points. There are two types at
\([9,5,\ge3]\), one type at \([15,6,6]\), and no cap lift
at \([27,7,12]\). The two lift steps are
\((|Y|,d)=(6,6),(12,12)\).
For convenience, the summary of the last checks is
\[
\begin{array}{c|c|c}
d & \hbox{eligible residual types of dimension six}
  & \hbox{cap lifts of length 27}\\ \hline
11 & 1 & 0\\
12 & 1 & 0
\end{array}
\]
As before, these exclusions concern the number of alpha-points.
They do not determine whether the binary q-Fano plane exists.

\end{document}